\documentclass[12pt,reqno]{article}

\usepackage{amssymb}
\usepackage{amsmath}
 \usepackage{mathrsfs}
\usepackage{amsfonts}
\usepackage[colorlinks,linkcolor=red,anchorcolor=green,citecolor=blue]{hyperref}
\usepackage{graphicx,cite,enumerate,tikz,amsthm,amscd,bm,amssymb,changepage,mathrsfs}
\usepackage{indentfirst}
\newtheorem{proposition}{Proposition}[section]
\newtheorem{lemma}[proposition]{Lemma}
\newtheorem{theorem}[proposition]{Theorem}

\newtheorem{remark}[proposition]{Remark}

\renewcommand{\theequation}{\thesection.\arabic{equation}}
\renewcommand{\oddsidemargin}{5mm}

\begin{document}
\parindent 15pt
\renewcommand{\theequation}{\thesection.\arabic{equation}}
\renewcommand{\baselinestretch}{1.15}
\renewcommand{\arraystretch}{1.1}
\renewcommand{\vec}[1]{\bm{#1}}
\title{On the location of the maximum horizontal velocity in irrotational capillary-gravity waves\thanks{ Y. Zhang was supported by National Natural Science Foundation of
		China (No. 12301133), China Postdoctoral Science Foundation (No. 2023M741441, No. 2024T170353) and Jiangsu Education Department (No. 23KJB110007). Y. Bai was supported by National Natural Science Foundation of
		China (No. 12601196)}}
	\author{Yong Zhang$^{a}$\thanks{Email: 18842629891@163.com}~~~Yan Bai$^{b}$\thanks{Email:  baiyan61121@163.com}\thanks{Corresponding author. Email:  baiyan61121@163.com}\\
	{\small $^a$ School of Mathematical Sciences, Jiangsu University, Zhenjiang 212013, P.R. China}\\
	{\small $^b$ School of Mathematics and Statistics, Linyi University, Linyi 276005, P.R. China}
}
\date{}
\maketitle
\begin{abstract}
In this paper, we investigate the location of the maximum of the horizontal fluid velocity for two-dimensional irrotational capillary-gravity water waves of finite depth. Using the implicit function theorem, we construct a local branch of symmetric periodic traveling waves and show that, for these waves, the maximum of the horizontal fluid velocity is not attained at any wave crest. This result gives a negative answer to the question raised by Stan in \cite{S2025}, even in the irrotational case.
\\

  \textbf{Keywords:} Capillary-gravity water waves; horizontal fluid velocity; local bifurcation; symmetric periodic waves.  \\
 \textbf{AMS Subject Classification (2010):} 35A01, 35Q35, 76B15 .
\end{abstract}

\section{Introduction}
\setcounter{section}{1}
\setcounter{equation}{0}
In recent years, the qualitative properties of water waves have been extensively investigated, including the symmetry of water waves \cite{XLZ2024,H2008}, Liouville-type results \cite{M2023,CM2023,YZ2025,YZ2027}, and the relationship between symmetry and the traveling wave property \cite{E2009,K2015,KJ2015,S2025}. In particular, Ehrnström, Holden and Raynaud \cite{E2009} showed that a two-dimensional gravity water wave propagating over a flat bed is necessarily a traveling wave, provided that the free surface, the velocity field and the pressure are symmetric about a common vertical axis at any instant of time. In the setting of irrotational flows, Kogelbauer \cite{K2015} proved that it suffices to assume the symmetry of the free surface and of the horizontal velocity component at the free surface. Subsequently, this result was extended to water waves with constant vorticity in \cite{KJ2015}. More recently, Stan \cite{S2025} showed that similar conclusions remain valid in the presence of surface tension.

Another interesting problem in the study of water waves concerns the behavior of the maximum of the horizontal fluid velocity. This problem is closely related to the study of the onset of wave breaking. For two-dimensional irrotational gravity water waves, Constantin \cite{C2015} showed that the maximum of the horizontal fluid velocity is attained on the free surface and derived an equation relating its time evolution to the horizontal component of the pressure gradient. The result was subsequently extended by Martin \cite{M2016} to rotational water waves with constant vorticity $\omega>0$. In both papers, the free surface is represented parametrically, which allows for the occurrence of overhanging wave profiles.

In the presence of surface tension, Stan \cite{S2025} investigated the time evolution of the maximum of the horizontal fluid velocity for periodic water waves with constant vorticity $\omega\geq0$. It was shown that, as long as the symmetry of the free surface and of the horizontal velocity component at the free surface is preserved, the maximum of the horizontal fluid velocity remains constant in time. However, the location at which this maximum is attained is not determined by this result. In the absence of surface tension, for traveling waves satisfying the Taylor sign condition, the dynamic boundary condition implies that the maximum is attained at a critical point of the free surface. In the presence of surface tension, the pressure is no longer constant along the free surface, and the same argument does not apply. This leads to the following question raised in \cite{S2025}: Is the maximum of the horizontal fluid velocity attained at a wave crest when the surface tension coefficient is nonzero?

The aim of the present paper is to give a negative answer to this question in the class of symmetric periodic capillary-gravity water waves. More precisely, we construct a family of smooth irrotational capillary-gravity traveling waves for which the maximum of the horizontal fluid velocity is attained on the free surface but at none of the wave crests.

The rest of the paper is organized as follows. In Section 2, we present the governing equations and derive the height function formulation. In Section 3, we state the main theorem and characterize the kernel and range of the linearized operator. In Section 4, we use the implicit function theorem to construct a local branch of periodic waves and complete the proof of the main theorem.

\section{Preliminaries}\label{s2}
\setcounter{section}{2}
\setcounter{equation}{0}

In this section, we present the mathematical formulation
of two-dimensional capillary-gravity water waves
\cite{GD1984,RJ1997}.
We consider periodic waves propagating in the horizontal
$x$-direction over a flat impermeable bed.
The fluid domain is bounded above by the free surface
$y=\eta(t,x)$ and below by the bed $y=-d$, where $d>0$
is the undisturbed water depth.
The wavelength is $2\pi/k$, with $k>0$ denoting the wave number.

Let $(u,v)$ denote the velocity field and $P$ the pressure
within the fluid. The incompressibility condition reads
\begin{equation}\label{2.1}
	u_x+v_y=0,
\end{equation}
while the motion of the fluid is governed by the Euler equations
\begin{equation}\label{2.2}
	\begin{cases}
		u_t+uu_x+vu_y=-P_x,\\
		v_t+uv_x+vv_y=-P_y-g,
	\end{cases}
\end{equation}
where $g$ denotes the gravitational acceleration.
In the presence of surface tension, the dynamic boundary
condition takes the form
\begin{equation}\label{2.3}
	P=P_0-\sigma\frac{\eta_{xx}}
	{(1+\eta_x^2)^{3/2}}
	\qquad \text{on}\quad y=\eta(t,x),
\end{equation}
where $P_0$ is the constant atmospheric pressure and
$\sigma>0$ is the surface tension coefficient.
Moreover, the kinematic boundary conditions at the free
surface and the flat bed are given by
\begin{equation}\label{2.4}
	v=\eta_t+u\eta_x
	\qquad \text{on}\quad y=\eta(t,x)
\end{equation}
and
\begin{equation}\label{2.5}
	v=0
	\qquad \text{on}\quad y=-d,
\end{equation}
respectively; see \cite{RJ1997}.

We seek periodic traveling wave solutions with a constant
wave speed $c>0$, for which the free surface, the pressure
and the velocity field depend on $t$ and $x$ only through
$x-ct$. In a frame moving with the wave, the flow is
independent of time. Consequently, equations
\eqref{2.2}--\eqref{2.5} reduce to
\begin{equation}\label{m1}
	\begin{cases}
		(u-c)u_x+vu_y=-P_x
		& \text{in } -d<y<\eta(x),\\[2mm]
		(u-c)v_x+vv_y=-P_y-g
		& \text{in } -d<y<\eta(x),\\[2mm]
		v=(u-c)\eta_x
		& \text{on } y=\eta(x),\\[2mm]
		P=P_0-\sigma\displaystyle\frac{\eta_{xx}}
		{(1+\eta_x^2)^{3/2}}
		& \text{on } y=\eta(x),\\[3mm]
		v=0
		& \text{on } y=-d.
	\end{cases}
\end{equation}

In view of \eqref{2.1}, there exists a relative stream
function $\psi$ such that
\[
\psi_x=-v,\qquad \psi_y=u-c.
\]
By the kinematic boundary conditions in \eqref{m1},
$\psi$ is constant on both the free surface and the flat bed.
Without loss of generality, we normalize $\psi$ by setting
$\psi=0$ on $y=\eta(x)$.

For waves away from breaking, the horizontal fluid velocity
is typically smaller than the wave speed; see \cite{J1978}.
Throughout this paper, we assume that $u<c$ in the closed
fluid domain. It follows that $\psi_y<0$.
Let
\[
p_0=\int_{-d}^{\eta(x)}[u(x,y)-c]\,dy
\]
be the relative mass flux---it follows by differentiation,
using \eqref{2.1} and the steady kinematic conditions in \eqref{m1}, that this expression
is independent of $x\in\mathbb{R}$. Then by construction
$\psi=-p_0$ on the flat bottom.We can now pose problem
\eqref{2.1}--\eqref{2.5} in terms of $\psi$:
\begin{equation*}
	\begin{cases}
		\psi_y\psi_{xy}-\psi_x\psi_{yy}=-P_x
		& \text{in } -d<y<\eta(x),\\[2mm]
		-\psi_y\psi_{xx}+\psi_x\psi_{xy}=-P_y-g
		& \text{in } -d<y<\eta(x),\\[2mm]
		\psi=0
		& \text{on } y=\eta(x),\\[2mm]
		P=P_0-\sigma\displaystyle\frac{\eta_{xx}}
		{(1+\eta_x^2)^{3/2}}
		& \text{on } y=\eta(x),\\[3mm]
		\psi=-p_0
		& \text{on } y=-d,
	\end{cases}
\end{equation*}
where $P$, $\psi$ and $\eta$ are $2\pi/k$-periodic
in $x$, and $\psi_y<0$.

Let $\omega=v_x-u_y$ denote the vorticity.
Since $\psi_y<0$, it follows from the steady Euler equations
that the vorticity depends only on the stream function
(see \cite{CS2004}), namely,
\[
\omega=\gamma(\psi).
\]
Hence,
\[
\Delta\psi=-\gamma(\psi).
\]
Let
\[
\Gamma(p)=\int_0^p\gamma(-s)\,ds,
\qquad p_0\leq p\leq 0,
\]
and denote its minimum by $\Gamma_{\min}\leq 0$.
By Bernoulli's law, the quantity
\[
E=\frac{(c-u)^2+v^2}{2}+gy+P-\Gamma(-\psi)
\]
is constant throughout the fluid domain.
Since $\psi=0$ on the free surface, the dynamic boundary
condition yields
\[
E=\frac{(c-u)^2+v^2}{2}+g\eta+P_0
-\sigma\frac{\eta_{xx}}{(1+\eta_x^2)^{3/2}}.
\]
Setting $Q=2(E-P_0+gd)$, we obtain
\[
|\nabla\psi|^2+2g(y+d)
-2\sigma\frac{\eta_{xx}}{(1+\eta_x^2)^{3/2}}
=Q
\qquad \text{on}\quad y=\eta(x).
\]
Thus, the steady water wave problem can be reformulated as
\[
\begin{cases}
	\Delta\psi=-\gamma(\psi)
	& \text{in}\quad -d<y<\eta(x),\\[2mm]
	|\nabla\psi|^2+2g(y+d)
	-2\sigma\displaystyle\frac{\eta_{xx}}
	{(1+\eta_x^2)^{3/2}}=Q
	& \text{on}\quad y=\eta(x),\\[3mm]
	\psi=0
	& \text{on}\quad y=\eta(x),\\[2mm]
	\psi=-p_0
	& \text{on}\quad y=-d.
\end{cases}
\]

To eliminate the unknown free boundary, we employ the
Dubreil--Jacotin transformation \cite{D1934}
\[
q=x,\qquad p=-\psi(x,y).
\]
Since $\psi_y<0$, this transformation maps the fluid domain
over one wavelength onto the fixed rectangle
\[
R=\left\{(q,p)\in\mathbb{R}^2:
0<q<2\pi/k,\ p_0<p<0\right\}.
\]
Let $h(q,p)=y+d$ be the height function, which measures
the vertical distance from the flat bed.
A direct calculation gives
\[
h_q=\frac{v}{u-c},
\qquad
h_p=\frac{1}{c-u}.
\]
Consequently,
\[
v=-\frac{h_q}{h_p},
\qquad
u=c-\frac{1}{h_p},
\]
and
\[
\partial_x=\partial_q-\frac{h_q}{h_p}\partial_p,
\qquad
\partial_y=\frac{1}{h_p}\partial_p.
\]
Moreover, in the new variables, we have
$\omega=\gamma(-p)$ and $\eta(x)=h(q,0)-d$.

In the present paper, we are concerned with irrotational
flows, that is, $\gamma\equiv0$.
Using the above relations, we obtain the height function
formulation
\begin{equation}\label{2.6}
	\begin{cases}
		(1+h_q^2)h_{pp}-2h_ph_qh_{pq}
		+h_p^2h_{qq}=0
		& \text{in}\quad p_0<p<0,\\[2mm]
		1+h_q^2+(2gh-Q)h_p^2
		-2\sigma\displaystyle\frac{h_p^2h_{qq}}
		{(1+h_q^2)^{3/2}}=0
		& \text{on}\quad p=0,\\[3mm]
		h=0
		& \text{on}\quad p=p_0,
	\end{cases}
\end{equation}
where $h$ is $2\pi/k$-periodic in $q$ and $h_p>0$
throughout $\overline{R}$. By \cite[Proposition 2.1]{W2006}, the steady Euler system
\eqref{2.1} and \eqref{m1}, with $v_x-u_y=0$, $u<c$, and prescribed relative mass flux $p_0$,
is equivalent to problem \eqref{2.6}.

\section{Main result}\label{s3}
\setcounter{section}{3}
\setcounter{equation}{0}
We take $k=1$ and denote the top and bottom of the reference strip
by $T=\{p=0\}$ and $B=\{p=p_0\}$, respectively.

\begin{theorem}\label{thm:main}
	Let
	\begin{equation}\label{a1}
		d_*=\tfrac12\log 3,\quad \lambda_*=\frac{6g}{11},\quad \sigma=\frac{g}{11},\quad p_0=-d_*\sqrt{\lambda_*},\quad c=\sqrt{\lambda_*},
	\end{equation}
	where $g$ is the gravitational constant of acceleration.
	Set
	\begin{equation}
		r=\sqrt{\frac{8+6d_*}{20+9d_*}},\qquad \lambda_{1,*}=-\frac{11\lambda_*r}{4+3d_*},\qquad Q_*=\lambda_*+2gd_*,
	\end{equation}
	There is an $\varepsilon_0>0$ and a branch of smooth exact Euler waves for  $0<\varepsilon<\varepsilon_0$, with the fixed quantities in \eqref{a1}, such that
	\begin{align}
		\lambda_\varepsilon&=\lambda_*+\varepsilon\lambda_{1,*}+O(\varepsilon^2),\\
		Q_\varepsilon&=Q(\lambda_\varepsilon),\qquad Q(\lambda)=\lambda-\frac{2gp_0}{\sqrt\lambda},\\
		\eta_\varepsilon(q)&=H(0;\lambda_\varepsilon)-d_*+\varepsilon(\cos q-r\cos 2q)+O(\varepsilon^2),\\
		U_\varepsilon(q)&=c-\sqrt{\lambda_\varepsilon}+\varepsilon\sqrt{\lambda_*}(2\cos q-\tfrac52r\cos 2q)+O(\varepsilon^2).
	\end{align}
	Here $H(p;\lambda)=(p-p_0)/\sqrt\lambda$ and $U_\varepsilon(q)=u_\varepsilon(q,\eta_\varepsilon(q))$. Moreover, the maximum of the horizontal fluid velocity is not attained at any wave crest.
\end{theorem}
In the irrotational case $\gamma=0$, the laminar
solutions given in \cite[Lemma 3.2]{W2006} take
the form
\begin{equation}
	H(p;\lambda)=\frac{p-p_0}{\sqrt{\lambda}},
	\qquad
	Q(\lambda)=\lambda-\frac{2gp_0}{\sqrt{\lambda}},
	\qquad \lambda>0.
\end{equation}
Let
\[
w(q,p)=h(q,p)-H(p;\lambda).
\]
For a fixed $0<\alpha<1$, we introduce the
following Banach spaces:
\[
X=\{w\in C^{4+\alpha}_{\rm per,even}
(\overline R):w|_B=0\}
\]
and
\[
Y=C^{2+\alpha}_{\rm per,even}(\overline R)
\times C^{2+\alpha}_{\rm per,even}(T),
\]
where the subscripts ${\rm per}$ and ${\rm even}$
indicate that the functions are $2\pi$-periodic
and even in $q$, respectively.
From \eqref{2.6}, we define the nonlinear
operator
\[
F:\mathcal{U}\subset (0,\infty)\times X
\longrightarrow Y,
\qquad
F(\lambda,w)=(F_1(\lambda,w),F_2(\lambda,w)),
\]
where
\begin{equation}\label{F1}
	F_1(\lambda,w)
	=(1+w_q^2)w_{pp}
	-2(H_p+w_p)w_qw_{pq}
	+(H_p+w_p)^2w_{qq},
\end{equation}
and
\begin{equation}\label{F2}
	\begin{aligned}
		F_2(\lambda,w)
		=1+w_q^2
		+(2g(H+w)-Q(\lambda))(H_p+w_p)^2-2\sigma\frac{(H_p+w_p)^2w_{qq}}
		{(1+w_q^2)^{3/2}}.
	\end{aligned}
\end{equation}
It is obvious that $F$ is analytic on
$\mathcal{U}$ and
\[
F(\lambda,0)=0
\quad\text{for all }\lambda>0.
\]
Thus, finding non-laminar solutions of
\eqref{2.6} is equivalent to finding nontrivial
solutions of
\[
F(\lambda,w)=0.
\]

Next, we talk about the kernel and range of linearization of the operator $F$ at $w=0$. As same as the discuss the [1], at $w=0$ the linearization is
\begin{equation}\label{b1}
	L_\lambda w=F_w(\lambda,0)w=\left(w_{pp}+\lambda^{-1}w_{qq},\frac2\lambda(gw-\lambda^{3/2}w_p-\sigma w_{qq})|_T\right).
\end{equation}

\begin{lemma}
	For $\lambda=\lambda_*$ the null space of $F_w(\lambda_*,0)$ is two-dimensional.
\end{lemma}
\begin{proof}
Let \(m\in\ker L_\lambda\) and expand \(m\) in cosine modes. For each \(n\ge0\), it follows from the equation \(L_\lambda m=0\) that we can obtain the following problem for \(M_n\):
\begin{equation}\label{b2}
	M_n''-\frac{n^2}{\lambda}M_n=0,\quad M_n(p_0)=0,\quad \lambda^{3/2}M_n'(0)=(g+\sigma n^2)M_n(0).
\end{equation}
For $n\geq1$, a nonzero solution $M_n$ satisfying $M_n(0)\ne0$ by uniqueness
for the ODE in \eqref{b2}, so we may normalize $M_n(0)=1$.
Then, from \eqref{b2}, we have
\begin{equation}\label{b3}
	M_n(p;\lambda)=\frac{\sinh(n(p-p_0)/\sqrt\lambda)}{\sinh(n|p_0|/\sqrt\lambda)}
\end{equation}
and the dispersion equation is
\begin{equation}\label{b4}
	\ell_n(\lambda):=g+\sigma n^2-\lambda n\coth(n|p_0|/\sqrt\lambda)=0.
\end{equation}
By the \eqref{a1}, we have $|p_0|/\sqrt{\lambda_*}=d_*$, $\coth d_*=2$ and $2\coth(2d_*)=5/2$. Substitute these into \eqref{b4}, we obtain that  $$\ell_1(\lambda_*)=\ell_2(\lambda_*)=0.$$

For $n=0$, the interior equation and the bed condition in \eqref{b2} give
$M_0(p)=M_0(0)(p-p_0)/|p_0|$. For a nonzero $M_0$, the top condition would require
$g=\lambda_*/d_*$, whereas
$d_*=\operatorname{arctanh}(1/2)>1/2+1/24+1/160>6/11$.
For $n\geq3$, it follows from $\coth(nd_*)=(3^n+1)/(3^n-1)$ that
\[
 \frac{11}{g}\ell_n(\lambda_*)
 =(n-3)^2+2-\frac{12n}{3^n-1}>0,
\]
where $3^n-1>6n$ for $n\geq3$ by induction.
Thus no other modes belong to the kernel.

Take
\begin{equation}\label{b5}
	m_n(p)=M_n(p;\lambda_*),\qquad \phi_n(q,p)=m_n(p)\cos(nq),\quad n=1,2.
\end{equation}
Hence,
\begin{equation}
	\ker L_{\lambda_*}=\operatorname{span}\{\phi_1,\phi_2\}.
\end{equation}
We have proved this lemma.
\end{proof}

Write $a=\sqrt{\lambda_*}$ and $L=L_{\lambda_*}$. The linear operator is Fredholm of index zero, as in \cite[Lemma 3.5]{W2006}. Hence, as the result of \cite[Lemma 3.8]{W2006}, we have the following lemma.
\begin{lemma}
	The pair $(A,B)$ belongs to the range of
	the linear operator $\mathcal{F}_w(\lambda_*,0)$ if and only
	if it satisfies
	$$C_n(A,B)=0.$$
Here
	\begin{equation}\label{b8}
		C_n(A,B)=\frac1\pi\left[a^3\int_R A\phi_n\,dq\,dp+\frac{a^2}{2}\int_T B\cos(nq)\,dq\right],\quad n=1,2,
	\end{equation}
	where  $\phi_j$ generates the null space of
	$\mathcal{F}_w(\lambda_*,0)$ defined as \eqref{b5}.
\end{lemma}

In order to use implicit function theorem to prove theorem \ref{thm:main}, we need following lemmas. First, we calculate the $C_n(F_{w\lambda}(\lambda_*,0)\phi_n)$.

\begin{lemma}
	For $n=1,2$, the following identity holds:
	\begin{equation}\label{b6}
		C_n(F_{w\lambda}(\lambda_*,0)\phi_n)
		=\frac{n^2}{a}\int_{p_0}^0 m_n^2\,dp
		-\frac32\mu_n
		=-\mu_n-\frac{n^2d_*}{2\sinh^2(nd_*)},
	\end{equation}
	where $\mu_n=n\coth(nd_*)$. In particular,
	\begin{equation}\label{b7}
		C_n(F_{w\lambda}(\lambda_*,0)\phi_n)
		=\ell_n'(\lambda_*).
	\end{equation}
\end{lemma}

\begin{proof}
	From \eqref{b1} and \eqref{b5}, we have
	\[
	F_{w\lambda}(\lambda_*,0)\phi_n
	=\left(
	\frac{n^2}{a^4}m_n\cos(nq),
	-\frac{3}{a}m_n'(0)\cos(nq)
	\right).
	\]
	Hence, using \eqref{b1} and the fact that
	$\int_0^{2\pi}\cos^2(nq)\,dq=\pi$, we obtain
	\begin{align*}
		C_n(F_{w\lambda}(\lambda_*,0)\phi_n)
		&=\frac{n^2}{a}\int_{p_0}^0 m_n^2\,dp
		-\frac{3a}{2}m_n'(0)\\
		&=\frac{n^2}{a}\int_{p_0}^0 m_n^2\,dp
		-\frac32\mu_n,
	\end{align*}
	where we have used
	\[
	am_n'(0)=n\coth(nd_*)=\mu_n.
	\]
	Note that
	\begin{align*}
		\int_{p_0}^0 m_n^2\,dp
		&=\frac{1}{\sinh^2(nd_*)}
		\int_{p_0}^0
		\sinh^2\left(\frac{n(p-p_0)}{a}\right)\,dp\\
		&=\frac{1}{2\sinh^2(nd_*)}
		\left[
		\frac{a}{2n}
		\sinh\left(\frac{2n(p-p_0)}{a}\right)-p
		\right]_{p_0}^0\\
		&=\frac{a\sinh(2nd_*)}{4n\sinh^2(nd_*)}
		-\frac{ad_*}{2\sinh^2(nd_*)}\\
		&=\frac{a}{2n}\coth(nd_*)
		-\frac{ad_*}{2\sinh^2(nd_*)}.
	\end{align*}
	Consequently,
	\[
	C_n(F_{w\lambda}(\lambda_*,0)\phi_n)
	=-\mu_n-\frac{n^2d_*}{2\sinh^2(nd_*)},
	\]
	which proves \eqref{b6}.
	
	On the other hand, let
	$d(\lambda)=|p_0|/\sqrt{\lambda}$. Then
	\[
	d'(\lambda)=-\frac{d(\lambda)}{2\lambda}.
	\]
	Differentiating
	\[
	\ell_n(\lambda)
	=g+\sigma n^2-\lambda n\coth(nd(\lambda))
	\]
	with respect to $\lambda$, we obtain
	\begin{align*}
		\ell_n'(\lambda)
		&=-n\coth(nd(\lambda))
		+\frac{\lambda n^2d'(\lambda)}
		{\sinh^2(nd(\lambda))}\\
		&=-n\coth(nd(\lambda))
		-\frac{n^2d(\lambda)}
		{2\sinh^2(nd(\lambda))}.
	\end{align*}
Taking $\lambda=\lambda_*$, we have
\begin{equation}\label{b9}
\ell_n'(\lambda_*)
=-\mu_n-\frac{n^2d_*}{2\sinh^2(nd_*)}.
\end{equation}
Thus, \eqref{b6} and \eqref{b9} give \eqref{b7}.
\end{proof}

Let $\phi=\phi_1+b\phi_2$. By expanding
$F(\lambda_*,t\phi)$ with respect to $t$, we have
\[
F(\lambda_*,t\phi)
=tF_w(\lambda_*,0)\phi
+\frac{t^2}{2}F_{ww}(\lambda_*,0)[\phi,\phi]
+O(t^3).
\]
Since $\phi\in\ker L$, by using \eqref{F1} and \eqref{F2}, we get
\[
F(\lambda_*,t\phi)
=t^2(A^{(2)},B^{(2)})+O(t^3),
\]
where
\begin{align}
	A^{(2)}
	&=\frac{2}{a}
	(\phi_p\phi_{qq}-\phi_q\phi_{qp}),
	\label{qua1}\\
	B^{(2)}
	&=\phi_q^2-a^2\phi_p^2
	+\frac{4g}{a}\phi\phi_p
	-\frac{4\sigma}{a}\phi_p\phi_{qq}.
	\label{qua2}
\end{align}

\begin{lemma}
	The following identities hold:
	\begin{align}
		\frac12 C_1
		(F_{ww}(\lambda_*,0)[\phi,\phi])
		&=\frac{11}{2}\lambda_*b,
		\label{qua3}\\
		\frac12 C_2
		(F_{ww}(\lambda_*,0)[\phi,\phi])
		&=\frac{11}{4}\lambda_*.
		\label{qua4}
	\end{align}
\end{lemma}

\begin{proof}
	We first calculate $C_n(0,B^{(2)})$ for $n=1,2$.
	Since $\phi\in\ker L$, we have
	\[
	g\phi-\sigma\phi_{qq}=a^3\phi_p
	\quad\text{on }T.
	\]
	Hence, combining this with \eqref{qua2}, we have
	\begin{align*}
		B^{(2)}
		=\phi_q^2-a^2\phi_p^2
		+\frac4a\phi_p(g\phi-\sigma\phi_{qq})=\phi_q^2+3a^2\phi_p^2
		\quad\text{on }T.
	\end{align*}
	Recall that
	\[
	\phi=m_1\cos q+bm_2\cos2q,
	\]
	where
	\[
	m_1(0)=m_2(0)=1,\qquad
	am_1'(0)=2,\qquad am_2'(0)=\frac52.
	\]
	Thus,
	\begin{align*}
		\phi_q(q,0)&=-\sin q-2b\sin2q,\\
		a\phi_p(q,0)&=2\cos q+\frac52b\cos2q.
	\end{align*}
	Consequently,
	\begin{align*}
		\frac{a^2}{2}B^{(2)}
		&=\frac{a^2}{2}
		\left[
		(\sin q+2b\sin2q)^2
		+3\left(2\cos q+\frac52b\cos2q\right)^2
		\right]\\
		&=a^2\bigg[
		\frac12\sin^2q
		+2b\sin q\sin2q
		+2b^2\sin^22q\\
		&\qquad\quad
		+6\cos^2q
		+15b\cos q\cos2q
		+\frac{75}{8}b^2\cos^22q
		\bigg]\\
		&=a^2\bigg[
		\frac{13}{4}+\frac{91}{16}b^2
		+\frac{17}{2}b\cos q
		+\frac{11}{4}\cos2q\\
		&\qquad\quad
		+\frac{13}{2}b\cos3q
		+\frac{59}{16}b^2\cos4q
		\bigg].
	\end{align*}
	By the orthogonality of the cosine functions, we have
	\begin{align}
		C_1(0,B^{(2)})
		&=\frac{a^2}{2\pi}
		\int_0^{2\pi}B^{(2)}\cos q\,dq
		=\frac{17}{2}a^2b,
		\label{qua5}\\
		C_2(0,B^{(2)})
		&=\frac{a^2}{2\pi}
		\int_0^{2\pi}B^{(2)}\cos2q\,dq
		=\frac{11}{4}a^2.
		\label{qua6}
	\end{align}
	
	Next, we calculate $C_n(A^{(2)},0)$ for $n=1,2$. Note that
	\begin{align*}
		\phi_p&=m_1'\cos q+bm_2'\cos2q,~~\phi_q=-m_1\sin q-2bm_2\sin2q,\\
		\phi_{qq}&=-m_1\cos q-4bm_2\cos2q,~~\phi_{qp}=-m_1'\sin q-2bm_2'\sin2q.
	\end{align*}
	Substituting these into \eqref{qua1}, we obtain
	\begin{align*}
		A^{(2)}
		&=\frac2a\big[
		-m_1m_1'(\cos^2q+\sin^2q)
		-4b^2m_2m_2'(\cos^22q+\sin^22q)\\
		&\qquad
		-b(4m_1'm_2+m_1m_2')\cos q\cos2q
		-2b(m_1m_2'+m_1'm_2)\sin q\sin2q
		\big]\\
		&=-\frac2a(m_1m_1'+4b^2m_2m_2')
		-\frac{3b}{a}(m_1m_2'+2m_1'm_2)\cos q
		+\frac{b}{a}(m_1m_2'-2m_1'm_2)\cos3q.
	\end{align*}
Then
	\begin{align*}
		C_1(A^{(2)},0)
		&=\frac{a^3}{\pi}
		\int_{p_0}^0\int_0^{2\pi}
		A^{(2)}m_1\cos q\,dq\,dp\\
		&=-3a^2b\int_{p_0}^0
		(m_1^2m_2'+2m_1m_1'm_2)\,dp\\
		&=-3a^2b\int_{p_0}^0(m_1^2m_2)'\,dp\\
		&=-3a^2b.
	\end{align*}
	Here we used
	$m_1(p_0)=m_2(p_0)=0$ and
	$m_1(0)=m_2(0)=1$. Similarly, by the orthogonality of the cosine functions,
	we obtain
	\[
	C_2(A^{(2)},0)
	=\frac{a^3}{\pi}\int_{p_0}^0\int_0^{2\pi}
	A^{(2)}m_2\cos2q\,dq\,dp=0.
	\]
	Combining these results with
	\eqref{qua5} and \eqref{qua6}, we obtain
	\begin{align*}
		C_1(A^{(2)},B^{(2)})
		=C_1(A^{(2)},0)+C_1(0,B^{(2)})=-3a^2b+\frac{17}{2}a^2b=\frac{11}{2}a^2b,
	\end{align*}
	and
	\[
	C_2(A^{(2)},B^{(2)})
	=C_2(A^{(2)},0)+C_2(0,B^{(2)})
	=\frac{11}{4}a^2.
	\]
Thus, \eqref{qua3} and \eqref{qua4} follow from
$a^2=\lambda_*$ and the definition of $(A^{(2)},B^{(2)})$.
\end{proof}

\section{Proof of the theorem~\ref{thm:main}}
In this section, we use the implicit function theorem to prove the theorem~\ref{thm:main}.
\begin{proof}
	We divide the proof of the theorem \ref{thm:main} into three parts.

\textbf{Step 1.} We prove the existence of the local bifurcation solutions.

Recall that
\[
\ker L=\operatorname{span}\{\phi_1,\phi_2\},
\qquad
\operatorname{Ran}L=\ker C_1\cap\ker C_2,
\]
where $L=F_w(\lambda_*,0)$.
Let
\[
X_1=\left\{
v\in X:
\int_0^{2\pi}v(q,0)\cos(nq)\,dq=0,\
n=1,2
\right\}.
\]
Since $\phi_n(q,0)=\cos(nq)$, $n=1,2$, we have
\[
X=\ker L\oplus X_1.
\]
Define the projection $\Pi:Y\to Y$ by
\[
\Pi(A,B)=
\left(
0,\frac2{a^2}
\left\{
C_1(A,B)\cos q+C_2(A,B)\cos2q
\right\}
\right).
\]
Note that
\[
C_i\left(0,\frac2{a^2}\cos(jq)\right)
=\delta_{ij},
\qquad i,j=1,2,
\]
 where $\delta_{ij}$ denotes the Kronecker delta. Then, we have
 \[
C_i(\Pi(A,B))=C_i(A,B),
\qquad i=1,2,
\]
and hence $\Pi^2=\Pi$. Moreover,
\[
\ker\Pi=\ker C_1\cap\ker C_2
=\operatorname{Ran}L.
\]
Thus,
\[
(I-\Pi)Y=\operatorname{Ran}L.
\]

Since $X=\ker L\oplus X_1$, $L|_{X_1}$ is injective.
On the other hand, for any $y\in\operatorname{Ran}L$,
there exists $w\in X$ such that $Lw=y$.
Let
\[
w=c_1\phi_1+c_2\phi_2+v,
\qquad v\in X_1,
\]
we have
\[
y=Lw=Lv.
\]
Hence, $L|_{X_1}$ is also surjective onto
$\operatorname{Ran}L$.
By the bounded inverse theorem,
\[
L|_{X_1}:X_1\longrightarrow\operatorname{Ran}L
\]
is a bounded isomorphism.

We look for solutions of $F(\lambda,w)=0$ of the form
\begin{equation}\label{loc1}
	w=\varepsilon(\phi_1+b\phi_2)+v,
	\qquad
	\lambda=\lambda_*+\varepsilon\lambda_1,
	\qquad v\in X_1.
\end{equation}
Then $F(\lambda,w)=0$ is equivalent to
\begin{align}
	&(I-\Pi)F(\lambda_*+\varepsilon\lambda_1,
	\varepsilon(\phi_1+b\phi_2)+v)=0,
	\label{loc2}\\
	&C_j(F(\lambda_*+\varepsilon\lambda_1,
	\varepsilon(\phi_1+b\phi_2)+v))=0,
	\quad j=1,2.
	\label{loc3}
\end{align}

We first solve \eqref{loc2} for $v$.
Note that \eqref{loc2} holds for $\varepsilon=0$
and $v=0$. Moreover, the partial derivative of
the left-hand side of \eqref{loc2} with respect to
$v$ at $\varepsilon=0$ and $v=0$ is given by
\[
(I-\Pi)F_w(\lambda_*,0)|_{X_1}
=L|_{X_1},
\]
which is a bounded isomorphism from $X_1$ onto
$\operatorname{Ran}L$. Therefore, by the analytic implicit function theorem\cite{B2003},
for any fixed $(b_*,\lambda_{1,*})\in\mathbb{R}^2$,
there exists a unique analytic mapping
\[
v=v(\varepsilon,b,\lambda_1)\in X_1
\]
defined in a neighborhood of $(0,b_*,\lambda_{1,*})$
such that \eqref{loc2} holds and
\[
v(0,b,\lambda_1)=0.
\]

Differentiating \eqref{loc2} with respect to
$\varepsilon$ at $\varepsilon=0$, we obtain
\begin{align*}
	0=(I-\Pi)\big[
	\lambda_1F_\lambda(\lambda_*,0)+L(\phi_1+b\phi_2)
	+Lv_\varepsilon(0,b,\lambda_1)
	\big].
\end{align*}
Since $F(\lambda,0)=0$ and
$\phi_1,\phi_2\in\ker L$, we have
\[
F_\lambda(\lambda_*,0)=0,
\qquad
L(\phi_1+b\phi_2)=0.
\]
Thus,
\[
Lv_\varepsilon(0,b,\lambda_1)=0.
\]
Since $v_\varepsilon(0,b,\lambda_1)\in X_1$
and $L|_{X_1}$ is injective, it follows that
\[
v_\varepsilon(0,b,\lambda_1)=0.
\]
Consequently,
\begin{equation}\label{loc4}
	v(\varepsilon,b,\lambda_1)
	=\varepsilon^2v_2+O(\varepsilon^3),
\end{equation}
where
\[
v_2=\frac12v_{\varepsilon\varepsilon}
(0,b,\lambda_1)\in X_1.
\]

We next solve \eqref{loc3}.
For simplicity, write $\phi=\phi_1+b\phi_2$.
By \eqref{loc1} and \eqref{loc4}, we have
\begin{align*}
	F(\lambda,w)
	&=F(\lambda_*,0)
	+\varepsilon\lambda_1F_\lambda(\lambda_*,0)
	+\varepsilon L\phi
	+\varepsilon^2Lv_2
	+\frac{\varepsilon^2\lambda_1^2}{2}
	F_{\lambda\lambda}(\lambda_*,0)\\
	&\quad
	+\varepsilon^2\lambda_1
	F_{w\lambda}(\lambda_*,0)\phi
	+\frac{\varepsilon^2}{2}
	F_{ww}(\lambda_*,0)[\phi,\phi]
	+O(\varepsilon^3).
\end{align*}
Using $F(\lambda,0)=0$ and $\phi\in\ker L$,
we obtain
\begin{equation}\label{loc5}
	\begin{aligned}
		F(\lambda,w)
		=\varepsilon^2\bigg[
		Lv_2
		+\lambda_1F_{w\lambda}(\lambda_*,0)\phi+\frac12F_{ww}(\lambda_*,0)[\phi,\phi]
		\bigg]+O(\varepsilon^3).
	\end{aligned}
\end{equation}
Since $Lv_2\in\operatorname{Ran}L$, we have
\[
C_j(Lv_2)=0,\qquad j=1,2.
\]
Hence, applying $C_j$ to \eqref{loc5}, we obtain
\begin{equation}\label{loc6}
	\begin{aligned}
		C_j(F(\lambda,w))
		=\varepsilon^2\bigg[
		&\lambda_1
		C_j(F_{w\lambda}(\lambda_*,0)\phi)+\frac12C_j
		(F_{ww}(\lambda_*,0)[\phi,\phi])
		\bigg]+O(\varepsilon^3),
	\end{aligned}
\end{equation}
where $j=1,2$.
By the orthogonality of the cosine functions,
\[
C_i(F_{w\lambda}(\lambda_*,0)\phi_j)=0,
\qquad i\neq j,\quad i,j=1,2.
\]
Thus, by \eqref{b7}, we have
\begin{align*}
	C_1(F_{w\lambda}(\lambda_*,0)\phi)
	&=\ell_1'(\lambda_*),\\
	C_2(F_{w\lambda}(\lambda_*,0)\phi)
	&=b\ell_2'(\lambda_*).
\end{align*}
Combining these identities with
\eqref{qua3}, \eqref{qua4} and \eqref{loc6},
we obtain
\begin{align}
	C_1(F(\lambda,w))
	&=\varepsilon^2
	\left[
	\lambda_1\ell_1'(\lambda_*)
	+\frac{11}{2}\lambda_*b
	\right]+O(\varepsilon^3),
	\label{loc7}\\
	C_2(F(\lambda,w))
	&=\varepsilon^2
	\left[
	b\lambda_1\ell_2'(\lambda_*)
	+\frac{11}{4}\lambda_*
	\right]+O(\varepsilon^3).
	\label{loc8}
\end{align}

For $\varepsilon\neq0$, let
\begin{equation}\label{loc9}
	\begin{aligned}
		G_j(\varepsilon,b,\lambda_1)
		=\frac1{\varepsilon^2}
		C_j\big(
		F(\lambda_*+\varepsilon\lambda_1,\varepsilon(\phi_1+b\phi_2)
		+v(\varepsilon,b,\lambda_1))
		\big),
	\end{aligned}
\end{equation}
where $j=1,2$.
By the analyticity of $F$ and $v$,
together with \eqref{loc7} and \eqref{loc8},
$G_j$ admits an analytic extension to
$\varepsilon=0$, with
\begin{align}
	G_1(0,b,\lambda_1)
	&=\lambda_1\ell_1'(\lambda_*)
	+\frac{11}{2}\lambda_*b,
	\label{loc10}\\
	G_2(0,b,\lambda_1)
	&=b\lambda_1\ell_2'(\lambda_*)
	+\frac{11}{4}\lambda_*.
	\label{loc11}
\end{align}

Recall that
\[
\coth d_*=2,\qquad
\coth(2d_*)=\frac54.
\]
Using the identity $\frac1{\sinh^2 x}=\coth^2x-1$
and \eqref{b9}, we obtain
\begin{align*}
	\ell_1'(\lambda_*)
	&=-2-\frac{d_*}{2\sinh^2d_*}
	=-\left(2+\frac32d_*\right),\\
	\ell_2'(\lambda_*)
	&=-\frac52-\frac{2d_*}{\sinh^2(2d_*)}
	=-\left(\frac52+\frac98d_*\right).
\end{align*}
Thus, the equations
\[
G_1(0,b,\lambda_1)=G_2(0,b,\lambda_1)=0
\]
are equivalent to
\begin{equation}\label{loc12}
	\left\{
	\begin{aligned}
		&-\left(2+\frac32d_*\right)\lambda_1
		+\frac{11}{2}\lambda_*b=0,\\
		&-\left(\frac52+\frac98d_*\right)b\lambda_1
		+\frac{11}{4}\lambda_*=0.
	\end{aligned}
	\right.
\end{equation}
From the first equation of \eqref{loc12}, we have
\begin{equation}\label{loc13}
	\lambda_1=\frac{11\lambda_*b}{4+3d_*}.
\end{equation}
Substituting \eqref{loc13} into the second equation
of \eqref{loc12}, we obtain
\[
-\left(\frac52+\frac98d_*\right)
\frac{11\lambda_*b^2}{4+3d_*}
+\frac{11}{4}\lambda_*=0,
\]
which gives
\[
b^2=\frac{8+6d_*}{20+9d_*}.
\]
Let
\[
r=\sqrt{\frac{8+6d_*}{20+9d_*}}.
\]
We choose
\begin{equation}\label{loc14}
	b_*=-r,\qquad
	\lambda_{1,*}
	=-\frac{11\lambda_*r}{4+3d_*}.
\end{equation}
Then
\[
G_1(0,b_*,\lambda_{1,*})
=G_2(0,b_*,\lambda_{1,*})=0.
\]

We now calculate the Jacobian matrix of
$(G_1,G_2)$ with respect to $(\lambda_1,b)$
at $(0,b_*,\lambda_{1,*})$.
From \eqref{loc10} and \eqref{loc11}, we have
\[
\frac{\partial(G_1,G_2)}
{\partial(\lambda_1,b)}
(0,b_*,\lambda_{1,*})
=
\begin{pmatrix}
	-\left(2+\frac32d_*\right)
	&\frac{11}{2}\lambda_*\\[2mm]
	-\left(\frac52+\frac98d_*\right)b_*
	&-\left(\frac52+\frac98d_*\right)\lambda_{1,*}
\end{pmatrix}.
\]
Hence, by \eqref{loc13},
\begin{align*}
	&\det\frac{\partial(G_1,G_2)}
	{\partial(\lambda_1,b)}
	(0,b_*,\lambda_{1,*})\\
	&\quad=
	\left(\frac52+\frac98d_*\right)
	\left[
	\left(2+\frac32d_*\right)\lambda_{1,*}
	+\frac{11}{2}\lambda_*b_*
	\right]\\
	&\quad=
	11\lambda_*
	\left(\frac52+\frac98d_*\right)b_*
	\neq0.
\end{align*}

Therefore, by the analytic implicit function theorem\cite{S2002},
there exist $\varepsilon_0>0$ and analytic functions
$b=b(\varepsilon)$ and
$\lambda_1=\lambda_1(\varepsilon)$
for $|\varepsilon|<\varepsilon_0$ such that
\[
G_j(\varepsilon,b(\varepsilon),
\lambda_1(\varepsilon))=0,
\qquad j=1,2,
\]
with
\[
b(0)=b_*=-r,\qquad
\lambda_1(0)=\lambda_{1,*}.
\]
In particular,
\begin{align*}
	b(\varepsilon)&=-r+O(\varepsilon),\\
	\lambda_1(\varepsilon)
	&=\lambda_{1,*}+O(\varepsilon).
\end{align*}

Let
\begin{align*}
	\lambda_\varepsilon
	&=\lambda_*+\varepsilon\lambda_1(\varepsilon),\\
	w_\varepsilon
	&=\varepsilon(\phi_1+b(\varepsilon)\phi_2)
	+v(\varepsilon,b(\varepsilon),
	\lambda_1(\varepsilon)).
\end{align*}
Then, by \eqref{loc2} and \eqref{loc9}, we have
\[
(I-\Pi)F(\lambda_\varepsilon,w_\varepsilon)=0
\]
and
\[
C_j(F(\lambda_\varepsilon,w_\varepsilon))=0,
\qquad j=1,2.
\]
The latter implies that
\[
\Pi F(\lambda_\varepsilon,w_\varepsilon)=0.
\]
Consequently,
\[
F(\lambda_\varepsilon,w_\varepsilon)=0.
\]

Moreover, by \eqref{loc4} and \eqref{loc14},
we have
\begin{align*}
	\lambda_\varepsilon
	&=\lambda_*-\frac{11\lambda_*r}{4+3d_*}
	\varepsilon+O(\varepsilon^2),\\
	w_\varepsilon
	&=\varepsilon(\phi_1-r\phi_2)
	+O(\varepsilon^2).
\end{align*}
Thus, the corresponding height function satisfies
\begin{equation}\label{loc15}
	\begin{aligned}
		h_\varepsilon(q,p)
		=H(p;\lambda_\varepsilon)
		+\varepsilon\big\{
		&m_1(p)\cos q\\
		&-rm_2(p)\cos2q
		\big\}
		+O(\varepsilon^2)
	\end{aligned}
\end{equation}
in $C^{4+\alpha}$. Since
\[
H_p(p;\lambda_\varepsilon)
=\frac1{\sqrt{\lambda_\varepsilon}}
\]
and $\|w_{\varepsilon,p}\|_\infty=O(|\varepsilon|)$,
we have $h_{\varepsilon,p}>0$ for sufficiently
small $|\varepsilon|$.
We assume that \(h_\varepsilon\in C^{m+\alpha}\) for \(m\ge4\). The top equation in \eqref{2.6} then expresses \(h_{\varepsilon,qq}|_T\) as a smooth function of \(h_\varepsilon,h_{\varepsilon,q},h_{\varepsilon,p}\) on \(T\), since \(\sigma>0\) and \(h_{\varepsilon,p}>0\). Hence \(h_\varepsilon|_T\in C^{m+1+\alpha}\). Using this trace together with the zero bed data, we apply Dirichlet Schauder estimates to the uniformly elliptic interior equation, whose coefficients belong to \(C^{m-1+\alpha}\), and obtain \(h_\varepsilon\in C^{m+1+\alpha}\). Iterating this argument, we get that \(h_\varepsilon\in C^\infty(\overline R)\).

Finally, the corresponding Bernoulli constant is
given by
\[
Q_\varepsilon=Q(\lambda_\varepsilon)
=\lambda_\varepsilon
+\frac{2g|p_0|}{\sqrt{\lambda_\varepsilon}}.
\]
This completes the proof of the existence of
the local bifurcation solutions.

\textbf{Step 2.} Reconstruction of the solutions to the Euler equations.

We now derive the expansions of the free surface
and the horizontal velocity.
By \eqref{loc15}, we have
\begin{equation}\label{rec6}
	h_\varepsilon(q,p)
	=H(p;\lambda_\varepsilon)
	+\varepsilon\big\{
	m_1(p)\cos q-rm_2(p)\cos2q
	\big\}
	+O(\varepsilon^2)
\end{equation}
in $C^{4+\alpha}(\overline R)$.
Since $H(0;\lambda_\varepsilon)=d(\lambda_\varepsilon)$
and $m_1(0)=m_2(0)=1$, it follows that
\begin{equation}\label{rec7}
	\eta_\varepsilon(x)
	=d(\lambda_\varepsilon)-d_*
	+\varepsilon(\cos x-r\cos2x)
	+O(\varepsilon^2)
\end{equation}
in $C^{4+\alpha}$.
Here $d_*$ is the depth of the bifurcation laminar flow and fixes the bed
at $y=-d_*$. The mean depth along the branch is
$d_*+\overline{\eta_\varepsilon}$, where \eqref{rec7} gives
\[
 \overline{\eta_\varepsilon}
 :=\frac{1}{2\pi}\int_0^{2\pi}\eta_\varepsilon(x)\,dx
 =-\frac{d_*\lambda_{1,*}}{2\lambda_*}\varepsilon+O(\varepsilon^2).
\]
	Invert $(q,p)\mapsto(x,y)=(q,h_\varepsilon(q,p)-d_*)$ and set
	$\psi_\varepsilon(x,y)=-p$. From \eqref{2.6}, we have
	$\Delta\psi_\varepsilon=0$ and $\psi_\varepsilon$ is constant on each boundary.
	With $u_\varepsilon=c+\psi_{\varepsilon,y}$,
	$v_\varepsilon=-\psi_{\varepsilon,x}$, we set
	\[
	P_\varepsilon=P_0+\frac{Q_\varepsilon}{2}
	-g(y+d_*)-\frac{|\nabla\psi_\varepsilon|^2}{2}.
	\]
	Incompressibility follows from the stream function, and differentiation of
	this pressure formula gives the momentum equations by irrotationality.
	The boundary values of $\psi_\varepsilon$ give the kinematic conditions,
	and the top equation in \eqref{2.6} gives the dynamic condition.
	
	We deduce from \eqref{loc15} and the uniform lower bound on \(h_{\varepsilon,p}\) that
	\((u_\varepsilon-c,v_\varepsilon)=(-\sqrt{\lambda_*},0)+O(\varepsilon)\)
	in \(C^1\) in the physical domain, and that \(\eta_\varepsilon'=O(\varepsilon)\).
	Therefore, on the free surface, the pressure formula gives
	\[
	P_{\varepsilon,y}-\eta_\varepsilon'P_{\varepsilon,x}
	=-g+O(\varepsilon)\leq -g/2
	\]
	for sufficiently small $\varepsilon>0$. This verifies the strict Taylor sign
	in \cite[condition (1)]{S2025}.

Differentiating \eqref{rec6} with respect to $p$,
we obtain
\begin{align*}
	h_{\varepsilon,p}(q,p)
	&=\frac1{\sqrt{\lambda_\varepsilon}}\quad+\varepsilon\big\{
	m_1'(p)\cos q-rm_2'(p)\cos2q
	\big\}
	+O(\varepsilon^2).
\end{align*}
Using
\[
m_1'(0)=\frac2{\sqrt{\lambda_*}},
\qquad
m_2'(0)=\frac5{2\sqrt{\lambda_*}},
\]
we have
\begin{equation}\label{rec8}
	h_{\varepsilon,p}(q,0)
	=\frac1{\sqrt{\lambda_\varepsilon}}
	+\frac{\varepsilon}{\sqrt{\lambda_*}}
	\left(2\cos q-\frac52r\cos2q\right)
	+O(\varepsilon^2).
\end{equation}
Taking the reciprocal of \eqref{rec8} and using
$\lambda_\varepsilon=\lambda_*+O(\varepsilon)$,
we obtain
\begin{align*}
	\frac1{h_{\varepsilon,p}(q,0)}
	&=\sqrt{\lambda_\varepsilon}
	-\frac{\varepsilon\lambda_\varepsilon}
	{\sqrt{\lambda_*}}
	\left(2\cos q-\frac52r\cos2q\right)
	+O(\varepsilon^2)\\
	&=\sqrt{\lambda_\varepsilon}
	-\varepsilon\sqrt{\lambda_*}
	\left(2\cos q-\frac52r\cos2q\right)
	+O(\varepsilon^2).
\end{align*}
Hence,
\begin{equation}\label{rec9}
	\begin{aligned}
		u_\varepsilon(x,\eta_\varepsilon(x))
		={}&c-\sqrt{\lambda_\varepsilon}+\varepsilon\sqrt{\lambda_*}
		\left(2\cos x-\frac52r\cos2x\right)
		+O(\varepsilon^2)
	\end{aligned}
\end{equation}
in $C^{3+\alpha}$.

\textbf{Setp 3.} Locations of the crests and the surface maxima
In what follows, we assume that $\varepsilon>0$
is sufficiently small.
Let
\[
f(x)=\cos x-r\cos2x,
\qquad
V(x)=2\cos x-\frac52r\cos2x.
\]
Recall that
\[
r^2=\frac{8+6d_*}{20+9d_*}.
\]
Since $d_*>0$, we have
\[
r^2-\frac25
=\frac{12d_*}{5(20+9d_*)}>0,
\]
and hence $r>1/4$. Differentiating $f$ and $V$ with respect to $x$,
we obtain
\begin{align*}
	f'(x)
	&=-\sin x+2r\sin2x=\sin x(-1+4r\cos x),
\end{align*}
and
\begin{align*}
	V'(x)
	&=-2\sin x+5r\sin2x=\sin x(-2+10r\cos x).
\end{align*}
Let
\[
x_c=\arccos\frac1{4r},
\qquad
x_v=\arccos\frac1{5r}.
\]
Then
\[
0<x_c<x_v<\frac\pi2.
\]
It follows that the critical points of $f$ in
$[-\pi,\pi)$ are
\[
0,\quad -\pi,\quad \pm x_c,
\]
while those of $V$ are
\[
0,\quad -\pi,\quad \pm x_v.
\]
Moreover, we have
\begin{align*}
	f''(x)
	&=\cos x(-1+4r\cos x)-4r\sin^2x,\\
	V''(x)
	&=\cos x(-2+10r\cos x)-10r\sin^2x.
\end{align*}
Consequently,
\begin{align*}
	f''(0)=4r-1>0,~~
	f''(\pi)=4r+1>0,~~
	f''(\pm x_c)=-4r\sin^2x_c<0,
\end{align*}
and
\begin{align*}
	V''(0)=10r-2>0,
	V''(\pi)=10r+2>0,
	V''(\pm x_v)=-10r\sin^2x_v<0.
\end{align*}
Thus, $f$ attains its minima locally at $0$ and $\pi$
and its maxima at $\pm x_c$, while $V$ attains its
minima locally at $0$ and $\pi$ and its maxima
at $\pm x_v$.

Next, we find the critical points of
$\eta_\varepsilon$ and
$u_\varepsilon(x,\eta_\varepsilon(x))$.
By \eqref{rec7} and \eqref{rec9}, we have
\begin{align}
	\frac{\eta_\varepsilon(x)
		-d(\lambda_\varepsilon)+d_*}{\varepsilon}
	&=f(x)+O(\varepsilon),
	\label{max1}\\
	\frac{u_\varepsilon(x,\eta_\varepsilon(x))
		-c+\sqrt{\lambda_\varepsilon}}
	{\varepsilon\sqrt{\lambda_*}}
	&=V(x)+O(\varepsilon),
	\label{max2}
\end{align}
where both expansions hold in $C^2$.
From \eqref{max1}, we have
\begin{align*}
	\frac{\eta_\varepsilon'(x)}{\varepsilon}
	&=f'(x)+O(\varepsilon),\\
	\frac{\eta_\varepsilon''(x)}{\varepsilon}
	&=f''(x)+O(\varepsilon)
\end{align*}
uniformly in $x$.
Since $\eta_\varepsilon$ is even and $2\pi$-periodic,
we have
\[
\eta_\varepsilon'(0)
=\eta_\varepsilon'(\pi)=0.
\]
Thus, $\eta_\varepsilon$ has exactly two troughs
at $0$ and $\pi$, and two crests at
$\pm x_{c,\varepsilon}$ in each period, where
$x_{c,\varepsilon}\to x_c$, as $\varepsilon\to 0$.
Since
\[
\eta_\varepsilon'(x_{c,\varepsilon})=0,
\]
we obtain
\[
f'(x_{c,\varepsilon})=O(\varepsilon).
\]
By the mean value theorem, there exists
$\xi_\varepsilon$ between $x_c$ and
$x_{c,\varepsilon}$ such that
\begin{align*}
	f'(x_{c,\varepsilon})
	&=f'(x_c)
	+f''(\xi_\varepsilon)
	(x_{c,\varepsilon}-x_c)=f''(\xi_\varepsilon)
	(x_{c,\varepsilon}-x_c).
\end{align*}
Since $\xi_\varepsilon\to x_c$, we have $f''(\xi_\varepsilon)\neq0$ and bounded. Hence,
\begin{equation}\label{max3}
	x_{c,\varepsilon}=x_c+O(\varepsilon).
\end{equation}

Similarly, by \eqref{max2} and the nondegeneracy
of the critical points of $V$, we conclude that
$u_\varepsilon(x,\eta_\varepsilon(x))$ has exactly
two local minima at $0$ and $\pi$ and two maxima
at $\pm x_{v,\varepsilon}$ in each period, where
\begin{equation}\label{max4}
	x_{v,\varepsilon}=x_v+O(\varepsilon).
\end{equation}
Moreover, since $x_c<x_v$, it follows from
\eqref{max3} and \eqref{max4} that
\[
0<x_{c,\varepsilon}<x_{v,\varepsilon}<\frac\pi2
\]
for sufficiently small $\varepsilon>0$.

We now compare the horizontal velocity at
$x_{c,\varepsilon}$ with that at $x_{v,\varepsilon}$.
Using $\cos2x=2\cos^2x-1$, we have
\begin{align*}
	V(x)
	&=2\cos x-\frac52r(2\cos^2x-1)\\
	&=\frac52r+2\cos x-5r\cos^2x\\
	&=\frac52r+\frac1{5r}
	-5r\left(\cos x-\frac1{5r}\right)^2.
\end{align*}
Since
\[
\cos x_v=\frac1{5r},
\qquad
\cos x_c=\frac1{4r},
\]
we obtain
\begin{align*}
	V(x_v)
	&=\frac52r+\frac1{5r},\\
	V(x_c)
	&=\frac52r+\frac1{5r}
	-5r\left(\frac1{4r}-\frac1{5r}\right)^2\\
	&=\frac52r+\frac3{16r}.
\end{align*}
Consequently,
\begin{equation}\label{max5}
	V(x_v)-V(x_c)=\frac1{80r}>0.
\end{equation}

By \eqref{max3} and \eqref{max4}, we have
\[
V(x_{c,\varepsilon})=V(x_c)+O(\varepsilon),
\qquad
V(x_{v,\varepsilon})=V(x_v)+O(\varepsilon).
\]
Hence, combining \eqref{rec9} with \eqref{max5},
we obtain
\begin{align}
	&u_\varepsilon(x_{v,\varepsilon},
	\eta_\varepsilon(x_{v,\varepsilon}))
	-u_\varepsilon(x_{c,\varepsilon},
	\eta_\varepsilon(x_{c,\varepsilon}))
	\notag\\
	&\quad=
	\varepsilon\sqrt{\lambda_*}
	\big(V(x_{v,\varepsilon})
	-V(x_{c,\varepsilon})\big)
	+O(\varepsilon^2)
	\notag\\
	&\quad=
	\varepsilon\sqrt{\lambda_*}
	\big(V(x_v)-V(x_c)\big)
	+O(\varepsilon^2)
	\notag\\
	&\quad=
	\frac{\varepsilon\sqrt{\lambda_*}}{80r}
	+O(\varepsilon^2)>0
	\label{max6}
\end{align}
for sufficiently small $\varepsilon>0$.
By symmetry, the same inequality holds at the
negative crest and the negative surface maximum. Thus, the maximum of the horizontal velocity is not
attained at any crest.

Note that the function \(u_\varepsilon\) is harmonic by incompressibility and irrotationality, and \eqref{rec9} shows that it is nonconstant. On the fluid domain with the periodic sides identified, the strong maximum principle implies that its maximum is attained on the boundary. On the bed, we have \(u_{\varepsilon,y}=v_{\varepsilon,x}=0\), since \(v_\varepsilon=0\) there. The Hopf boundary point lemma therefore rules out a bed maximum. Hence, in each period, the two surface maxima at \(\pm x_{v,\varepsilon}\) are the only points where the global maximum is attained.

This completes the proof of Theorem~\ref{thm:main}.
\end{proof}

\begin{remark}
	By \eqref{rec7}, we have
	\[
	\eta_\varepsilon'(x)
	=\varepsilon\sin x(-1+4r\cos x)
	+O(\varepsilon^2).
	\]
	Since
	\[
	x_{v,\varepsilon}=x_v+O(\varepsilon),
	\qquad
	\cos x_v=\frac1{5r},
	\]
	it follows that
	\begin{align*}
		\eta_\varepsilon'(x_{v,\varepsilon})
		&=\varepsilon\sin x_v
		(-1+4r\cos x_v)+O(\varepsilon^2)\\
		&=-\frac{\varepsilon}{5}\sin x_v
		+O(\varepsilon^2)<0
	\end{align*}
	for sufficiently small $\varepsilon>0$.
	Thus, the maximum of the horizontal velocity
	at $x_{v,\varepsilon}$ is attained on a
	descending part of the free surface.
	
	Moreover, by the kinematic boundary condition,
	we obtain
	\begin{align*}
		&v_\varepsilon(x_{v,\varepsilon},
		\eta_\varepsilon(x_{v,\varepsilon}))\\
		&\quad=
		\big(u_\varepsilon(x_{v,\varepsilon},
		\eta_\varepsilon(x_{v,\varepsilon}))-c\big)
		\eta_\varepsilon'(x_{v,\varepsilon})\\
		&\quad=
		\frac{\varepsilon\sqrt{\lambda_*}}5
		\sin x_v+O(\varepsilon^2)>0.
	\end{align*}
	In particular, the vertical velocity does not
	vanish at the points where the horizontal
	velocity attains its maximum.

	By the normalization in \eqref{loc1} and the definition of \(X_1\), we see that the first cosine coefficient of \(\eta_\varepsilon\) equals \(\varepsilon\), so its least period is \(2\pi\). Composing reflection about \(x=0\) with reflection about any axis \(x=s\), we obtain a translation by \(2s\). Hence the only reflection axes modulo \(2\pi\) are \(x=0\) and \(x=\pi\), both of which are local troughs.

	Thus, the above counterexample belongs to the
	class of symmetric periodic waves, but not to
	the class of waves that are symmetric about
	a crest.
\end{remark}


\end{document}